\documentclass{amsart}  \usepackage{xcolor,amssymb,amsthm,amsmath,enumitem}

\newtheorem{theorem}{Theorem} \newtheorem{lemma}{Lemma}     \newtheorem{remark}{Remark}

\title[The BO equation and its r/f dichotomy]{The Benjamin-Ono equation \\ and its revival/fractality dichotomy} \author[L. Boulton]{Lyonell Boulton} \email{L.Boulton@hw.ac.uk} \address{Department of Mathematics and Maxwell Institute for Mathematical Sciences, Heriot-Watt University, Edinburgh, EH14 4AS, United Kingdom} \author[B. Pelloni]{Beatrice Pelloni}\email{B.Pelloni@hw.ac.uk} \address{Department of Mathematics and Maxwell Institute for Mathematical Sciences, Heriot-Watt University, Edinburgh, EH14 4AS, United Kingdom} \date{9th December 2026}

\begin{document} \maketitle

\begin{abstract}We establish the specific nature of a revival-fractality dichotomy in the Benjamin-Ono equation subject to periodic boundary conditions. We show that, in complete analogy to the equation with only the linear part, the revival regime leads to the formation of jumps and cusps in the solution, while the fractality regime leads to a behaviour strikingly similar to that of the periodic Schr\"{o}dinger equation. The proof of our main findings is based on two key observations. One is an explicit representation of the solution, recently employed by Gerard, Kappeler and Topalov, which gives its sharp smoothing properties. The other is an explicit so-called Bony decomposition of this representation. Both observations can be traced back to fundamental work of Tao and others, from the early 2000.\end{abstract}

\section{Introduction} \label{introduction}
We consider the periodic nonlinear  Benjamin-Ono equation \begin{equation} \label{BO} \tag{BO} \begin{aligned} &\partial_t u-\mathcal{H}\partial_x^2u+\partial_x u^2=0 \\ &u|_{t=0}=u_0,\end{aligned} \end{equation} on the circle, $\mathbb{T}=(-\pi,\pi]$, for real-valued initial data $u_0\in \mathrm{L}^2(\mathbb{T})$. Here $\mathcal H$ is the periodic Hilbert transform.  Our goal is to characterise rigorously and explicitly the revival/fractality behaviour of the solution.

We prove that, for initial conditions $u_0$ of low regularity, \eqref{BO} exhibits a dichotomy which is similar to the one documented previously for periodic linear PDEs with polynomial dispersion in \cite{chousionis2015,BFP2024,CKSKK2024}, the periodic non-linear KdV equation in \cite{erdougan2013global} and the periodic non-linear Schr\"{o}dinger equation in \cite{erdogan2013talbotpaper}. However, for the case of (BO) the dichotomy has a richer structure. We refer to a {\em dichotomy} to indicate that the regularity of $u$ in the space variable, $x\in\mathbb{T}$, depends on whether the time variable, $t\in\mathbb{R}$, lies in one or the other of two distinguished regimes: the set $2\pi\mathbb{Q}$ of {\em rational times}, and the set of {\em irrational times}, which is a subset of full measure in the complement, $\mathbb{R}\setminus 2\pi\mathbb{Q}$. 

The framework that enabled the rigorous mathematical study of this striking phenomenon, whose first heuristic description can be traced back to Talbot in the 1830's,  was laid in \cite{rodnianskikapitanski1999} and it has seen significant development in the last 15 years, as described in  \cite{erdougan2016dispersive,DaveSmithpaper,lamatematica}.

In Section~\ref{2} we establish the revival property of \eqref{BO} and in Section~\ref{3} the fractality. Our main results, Lemma~\ref{lema1} and Theorem~\ref{theorem2}, are complementary. They show that the specific character of the dichotomy is very similar to the one reported earlier in \cite{BMP2025}  for the linear part of \eqref{BO}, namely the dispersive equation 
\begin{equation} \label{LBO} \tag{LBO} \begin{aligned} &\partial_t v-\mathcal{H}\partial_x^2v+i\widehat{u_0^2}(0) v =0 \\ &v|_{t=0}=u_0.\end{aligned} \end{equation} According to Lemma~\ref{lema1} below, any initial discontinuity is revived at rational times, forming combinations of jumps and logarithmic cusps analogous to those observed in \eqref{LBO}. On the other hand, for irrational times, we show in Theorem~\ref{theorem2} that the solution of \eqref{BO} is H\"{o}lder continuous of order up-to but not necessarily including $\frac12$, with Sobolev regularity depending on that of $u_0$. Moreover, the graph of the solution in this regime is fractal, with bounds on its upper Minkowsky dimension identical to those obtained for \eqref{LBO} and the linear Schr\"{o}dinger equation, at exactly the same set of irrational times. Our findings settle several recent conjectures about \eqref{BO} and confirm the predictions of the numerical results presented in  \cite{chen2014numerical,PeterDavepaper,bronsard}. 

Assuming for the initial condition the threshold Sobolev regularity $\frac12$, Theorem~\ref{theorem2} in combination with Lemma~\ref{lema1} implies the following specific universal revival/fractality dichotomy in the equation \eqref{BO}. See also Remark~\ref{fractaldim}. 

\smallskip\emph{Let $u_0:\mathbb{T}\longrightarrow \mathbb{R}$ be of bounded variation.  \begin{enumerate}[label=\Roman*)] \item\label{I} Suppose that $u_0$ has a jump discontinuity at $x_0\in \mathbb{T}$. Then, for $t=2\pi\frac{p}{q}$, generically $u(t)$ will have a combination of jump discontinuities and cusps, at the points $x=x_0+\frac{2\pi k}{q}$ for $k\in\{0,\ldots,q-1\}$. The order of the singularity of these cusps is logarithmic and it is equal to that of the solution  $v(t)$ of  \eqref{LBO}. \item \label{II} For almost all irrational $t$, $u(t)\in\mathrm{C}^{\frac12 -}(\mathbb{T})$ where the set of full measure is independent of $u_0$ and it coincides with the analogous set for \eqref{LBO}.  \item \label{III} If $u_0\not\in \mathrm{H}^{\frac12}(\mathbb T),$ then $u(t)\not\in\mathrm{H}^{\frac12}(\mathbb{T})$  for any irrational times $t$.  \end{enumerate} The results of  \ref{II} and \ref{III}, taken together, imply that the graph of $u(t)$ has fractal dimension $\frac32$ for almost all irrational $t$.}

\smallskip
Our proof of these properties relies on the explicit representation of the solution employed in \cite{GKT2023} to determine the global well-posedness and smoothing properties of \eqref{BO} in sharp Sobolev regularity regimes. The argument we present is based on an analysis beyond the Sobolev scale that involves the Szeg\"{o} projection to obtain H\"{o}lder regularity estimates. As in the case of the fundamental work \cite{GKT2023} and other earlier references \cite{M2008,M2012}, we make crucial use of the mapping properties of an exponential gauge transformation, see \eqref{taogt} below, described over 20 years ago in \cite{Tao2004}. 

For this transformation to serve our purposes, we first establish a bespoke extension of the result in \cite[Lemma~3.2]{chousionis2015} about the solution of the linear Schr\"{o}dinger equation for initial data functions of bounded variation, see Lemma~\ref{prop1} in Section~\ref{3}. In the latter, we consider a larger space of initial conditions, which includes singularities such as logarithmic cusp discontinuities. 

We also present a proof of \ref{III}, though the conclusion also follows from the known regularity properties of the solution of BO, established in \cite{molinet, GKT2023}, and on the fact that the if $u(t,x)$ is a solution, then so is $\tilde u(-x,-t)$, so that the equation is time-reversible. Our proof uses an analysis of the frequency interaction between the implicit and the explicit terms in the representation of $u$. This relies on the action of the Szeg\"o projector involved in the gauge transformation and the fact that $u_0$ is real-valued. This analysis is based on a technique known as the paraproduct or Bony decomposition of the product in the different terms of \eqref{taogt}. The argument we present to prove Lemma~\ref{lyonew} in Section~\ref{3}
 is similar to the one described in \cite[Appendix A]{taobook} for the proof of boundedness of Sobolev~1 multiplication operators in Sobolev~$\frac12<r<1$ spaces. 

\section{Notation, function spaces and classical inequalities} \label{1}
Given a set $A$ and functions $f,g:A\longrightarrow [0,\infty)$, following modern convention we write $f(a) \gtrsim g(a)$ and $g(a) \lesssim f(a)$ for all $a\in A$, to denote that there exists a constant $m>0$ such that $f(a) \ge m g(a)$ for all $a\in A$.  We will write $f(a) \sim g(a)$, if both $f(a)\gtrsim g(a)$ and $f(a)\lesssim g(a)$ hold, for all $a\in A$. 

Let $e_n(x):=\frac{1}{\sqrt{2\pi}}\mathrm{e}^{i n x}$. We write the Fourier coefficients of a periodic distribution $f$ and its series representation on $\mathbb{T}:=(-\pi,\pi]$, as \[ \widehat{f}(n):=\frac{1}{\sqrt{2\pi}}\langle f,e_n\rangle= \frac {1}{2\pi }\int_{-\pi}^{\pi} f(y)e^{-iny}\,\mathrm{d}y \qquad \text{and} \qquad f=\sum_{n\in\mathbb{Z}}\widehat{f}(n)e_n.\]  

For $s>0$, we denote by $\mathrm{H}^s(\mathbb{T})\equiv \mathrm{H}^s$  the Sobolev space with the usual norm \[\|f\|^2_{\mathrm{H}^s}=\sum_{n\in\mathbb{Z}} (1+n^2)^{s}|\widehat{f}(n)|^2.\] The subspace of function with mean zero is \[\mathrm{H}^{s}_0(\mathbb{T})\equiv \mathrm{H}^{s}_0:=\mathrm{H}^s \ominus \operatorname{Span}\{e_0\}.\] 

We denote by $\Pi:\mathrm{H}^s(\mathbb{T})\longrightarrow \mathrm{H}^s(\mathbb{T})$, the Szeg\"{o} projection \[\Pi f:=\sum_{n=0}^\infty \widehat{f}(n) e_n.\] The Hilbert transform is, $\mathcal{H}:\mathrm{H}^s(\mathbb{T})\longrightarrow \mathrm{H}^s_0(\mathbb{T})$, with \[\mathcal{H}f=\sum_{n\in\mathbb{Z}}(-i)\operatorname{sgn}(n) \widehat{f}(n) e_n. \] From their definitions, the connection formula, $\frac12(I+i\mathcal H+P_0)=\Pi$,  where $P_0f:=\widehat{f}(0)$, follows immediately. 

The Littlewood-Paley projections are $P_0$ and  $P_m:\mathrm{L}^2(\mathbb{T})\longrightarrow \mathrm{L}^2(\mathbb{T})$, given by \[P_mf:=\sum_{n\in\mathrm{D}_m}\widehat{f}(n)e_n,\] for the dyadic set of frequencies $\mathrm{D}_m:=\{n\in\mathbb{N}:\; 2^{m-1}\leq |n| <2^{m}\}$. This choice implies that, $P_j\perp P_k$ for $j\not=k$ and \[  f=\sum_{m=0}^\infty P_mf\] for all $f\in \mathrm{L}^2(\mathbb{T})$. A combination of the triangle inequality in $\mathrm{L}^\infty(\mathbb{T})$ and the Cauchy-Schwartz inequality for sequences, yields \begin{equation} \label{ii)} \|P_jf\|_{\mathrm{L}^\infty}\leq 2^{\frac{j}{2}}\|P_jf\|_{\mathrm{L}^2},   \end{equation} for all $j\in\mathbb{N}$.

In what follows, we will often suppress the reference to $\mathbb{T}$ when we write function spaces. 

\begin{remark}[$H^s$ norm in terms of projections]\label{dodgy_but_true} The re-normalised family $\{f_n\}_{n\in\mathbb{Z}}$ with \[ f_n:=\frac{1}{(1+n^2)^{\frac{s}{2}}}e_n  \] is an orthonormal basis of $\mathrm{H}^{s}$ and the operator $B:\mathrm{L}^{2}\longrightarrow \mathrm{H}^{s}$ given by the linear extension of $Be_n:=f_n$ is an isometry. Set $Q_m:=BP_mB^{-1}:\mathrm{H}^{s}\longrightarrow \mathrm{H}^{s}$. Then, $Q_m$ are projections and \begin{equation} \label{renorm} \|f\|_{\mathrm{H}^s}^2=\sum_{m=0}^\infty \|Q_m f\|_{\mathrm{H}^s}^2,\end{equation} for all $f\in \mathrm{H}^s$. This implies that \begin{equation} \label{iii)} \|f\|^2_{\mathrm{H}^s}\sim \sum_{m=0}^\infty 2^{2ms}\|P_m f\|^2_{\mathrm{L}^2}, \end{equation} for all $f\in \mathrm{H}^s$. In order to prove this, note that \begin{align*} \|f\|^2_{\mathrm{H}^s}&=\sum_{m=0}^\infty \big\|P_m B^{-1}f\big\|_{\mathrm{L}^2}^2=\sum_{m=0}^\infty \left(\sum_{n\in \mathrm{D}_m}\big|\widehat{B^{-1}f}(n)\big|^2\right) \\ & \leq \sum_{m=0}^\infty 2^{2ms}\|P_mf\|^2_{\mathrm{L}^2} \end{align*} and that \begin{align*}\|P_mf\|_{\mathrm{L}^2}^2&=\sum_{n\in\mathrm{D}_m}\big| \langle f,e_n\rangle_{\mathrm{L}^2}\big|^2 = \sum_{n\in\mathrm{D}_m}\big|(1+n^2)^{\frac{s}{2}} \langle f,f_n\rangle_{\mathrm{L}^2}\big|^2 \\& =\sum_{n\in\mathrm{D}_m}\big|(1+n^2)^{-\frac{s}{2}} \langle f,f_n\rangle_{\mathrm{H}^s}\big|^2 \\& \lesssim 2^{-2ms}\sum_{n\in\mathrm{D}_m}\big| \langle f,f_n\rangle_{\mathrm{H}^s}\big|^2  =2^{-2ms} \|Q_mf\|_{\mathrm{H}^s}^2.\end{align*} Therefore, \eqref{iii)} follows from \eqref{renorm}. We make use of  \eqref{iii)} in several places below.\end{remark}

The operator of differentiation, $\partial_x:\mathrm{H}^s(\mathbb{T})\longrightarrow \mathrm{H}^{s-1}(\mathbb{T})$, is \[\partial_x f:=\sum_{n\in\mathbb{Z}}in\widehat{f}(n)e_n\] and the Volterra operator, $\partial_x^{-1}:\mathrm{H}^s(\mathbb{T})\longrightarrow \mathrm{H}_0^{s+1}(\mathbb{T})$, is \[\partial_x^{-1}f:=\sum_{n\not=0}\frac{-i}{n}\widehat{f}(n)e_n.\]

The space of bounded variation functions is $\mathrm{BV}(\mathbb{T})$ and $\mathrm{BV}_0$ is the subspace of those with mean zero. Let $\alpha \in (0, 1)$. The H\"{o}lder space, $\mathrm{C}^\alpha(\mathbb{T})$, is the space of functions $f : \mathbb{T} \longrightarrow \mathbb{C}$, such that \[\sup_{\substack{x\in\mathbb{T} \\ h\not=0}}\frac{|f(x+h)-f(x)|}{|h|^{\alpha}}<\infty.\] Adding $\|f\|_{\mathrm{L}^\infty}$ to this expression, defines a norm in $\mathrm{C}^\alpha$ and makes it a Banach space.

Finally, we adopt the convention \[\mathrm{H}^{r-}:=\bigcap_{\varepsilon>0} \mathrm{H}^{r-\varepsilon} \quad \text{and} \quad \mathrm{H}^{r+}:=\bigcup_{\epsilon>0} \mathrm{H}^{r+\varepsilon}.  \] 

\section{Schr\"{o}dinger's flow representation and revivals} \label{2}
A revival/fractality dichotomy in \eqref{BO} becomes evident through the representation of the solution in terms of the solution to a Schr\"{o}dinger equation. In the first part of this section, we describe this connection. In the second part we use it to establish the specific structure of the solution in the revival regime. The next section will be devoted to the fractality property. 

A gauge transformation of exponential type, employed in \cite{Tao2004} to study the global well-posedness of \eqref{BO} will be important in our arguments below. For real-valued functions $v\in \mathrm{H}_0^{s}(\mathbb{T})$, let \[\mathcal{G}(v)\in \Pi\big[\mathrm{H}^{s}_{0}(\mathbb{T})\big]\] be given by \begin{equation}\label{taogt} \mathcal{G}(v):=\partial_x\Pi\big[e^{-i\partial_x^{-1}v}\big]=\Pi \big[\partial_x e^{-i\partial_x^{-1}v}\big]=-i\Pi\big[v e^{-i\partial_x^{-1}v}\big].\end{equation} Note that \[\mathcal{G}\big[\operatorname{Span}\{e_0\}\big]=-i\Pi \big[\operatorname{Span} \{e_{-1}\}\big]=\{0\}\] and that  $P_0v=0$ implies that $P_0\big[\mathcal{G}(v)\big]=0$. From now on, we use these properties without further mention.

Let $u$ be the solution of \eqref{BO}. Consider the linear Schr\"{o}dinger equation, \begin{equation} \label{S} \tag{S} \begin{aligned} & \partial_t w+i\partial_x^2 w+i \widehat{u_0^2}(0) w=0 \\ &w|_{t=0}=w_0,\end{aligned} \end{equation} for $w_0=\mathcal{G}(u_0)$. Let \begin{equation}  \sigma(s):=\begin{cases} 2s &\text{ if }0\leq s<\frac 12 \\  1- & \text{ if }s=\frac 12 \\  1 & \text{ if } s>\frac 12.  \end{cases}  \label{reg} \end{equation} By virtue of \cite[Theorem~1.1]{GKT2023}, $u$ and $w$ are connected through the identity \begin{equation} u(t)=a(t)+2\operatorname{Re} \big[iw(t)e^{i\partial_x^{-1}u(t)}\big] \label{Mouline2} \end{equation} where $a(t)\in \mathrm{H}^{s+\sigma(s)}(\mathbb{T})$. Our results below depend crucially on this representation.

\begin{remark} \label{wellpo} As proved in \cite{M2008} and stated in the introduction of \cite{GKT2023}, for any $u_0\in \mathrm{L}^2(\mathbb{T})$, we know that $u(t)\in \mathrm{L}^2(\mathbb{T})$. Then, $\partial_x^{-1}u(t)\in \mathrm{H}^1(\mathbb{T})$, hence $e^{i\partial_x^{-1}u(t)}\in \mathrm{H}^1(\mathbb{T})\subset \mathrm{AC}(\mathbb{T})$.
\end{remark}

Let $u_0\in \mathrm{BV}_0(\mathbb{T})$.  According to this remark, \[\widetilde{u}_0:=\partial_x(e^{-i\partial_x^{-1}u_0})=-iu_0e^{-i\partial_x^{-1}u_0}\in \mathrm{BV}_0(\mathbb{T}).\] Moreover, $\widetilde{u}_0$ and $u_0$ have the same discontinuities with exactly the same jump amplitudes. Since \begin{equation}\label{wodef}  w_0=\mathcal{G}(u_0)= \Pi(\widetilde{u}_0)=\frac{1}{2} (I+i\mathcal{H}) \widetilde{u}_0, \end{equation} and the action of the Hilbert transform on jump discontinuities creates logarithmic cusps, then $w_0$ has a combination of jump and cusp discontinuities, located at the same place as the discontinuities of $u_0$. We now show that this implies that, $u(t)$ will also typically have jump and cusp discontinuities for $t\in2\pi \mathbb{Q}$. 

The solution to the linear Schr\"{o}dinger equation \eqref{S} is given by \[w(t)=e^{-i \widehat{u_0^2}(0) t} \sum_{n\in\mathbb{Z}}\widehat{w_0}(n)e^{in^2t}e_n,\] for all $t\in\mathbb{R}$. Then, the well known revival property for this equation implies that  \begin{equation} \label{revlinearpart} w\left(2\pi\frac{p}{q},x\right)=e^{-i\widehat{u_0^2}(0) 2\pi\frac{p}{q}}\sum_{k=0}^{q-1}\left[\frac{1}{q}\sum_{m=0}^{q-1} e^{2\pi i\frac{km+pm^2}{q}}\right] w_0\left(x-2\pi\frac{k}{q}\right) ,\end{equation}for $p,\,q\in\mathbb{N}$ co-prime.  
Our first lemma, about revivals in the solution of \eqref{BO}, follows from expression \eqref{revlinearpart}. 

\begin{lemma} \label{lema1} For $s> \frac16$, let $\sigma(s)$ be as in \eqref{reg}. Let $u$ be the solution of \eqref{BO} with  initial condition $u_0:\mathbb{T}\longrightarrow \mathbb{R}$ of regularity $u_0\in\mathrm{H}_0^{s}(\mathbb{T})$. For all $t\in\mathbb{R}$, \[u(t)=a(t)+\operatorname{Re}[b(t)c(t)],\] where $a(t)\in \mathrm{H}^{s+\sigma(s)}(\mathbb{T})$, $c(t)\in\mathrm{H}^{s+1}(\mathbb{T})$ and $b(t)$ has the following revival structure. For all co-prime numbers $p,\, q\in\mathbb{N}$,  \begin{equation*}\label{onlyb} b\Big(2\pi \frac{p}{q},x\Big)=\sum_{k=0}^{q-1}\left[\frac{1}{q}\sum_{m=0}^{q-1} e^{2\pi i\frac{km+pm^2}{q}}\right] \mathcal{G}[u_0]\Big(x-2\pi\frac{k}{q}\Big) . \end{equation*} \end{lemma}
\begin{proof}  Our claim follows immediately from \eqref{Mouline2}, Remark~\ref{wellpo} and \eqref{revlinearpart},  taking \[ b(t)=\sum_{n\in\mathbb{Z}}\widehat{w_0}(n)e^{in^2t}e_n\] and \[c(t)=2ie^{i\big[\partial_x^{-1}u(t)-\widehat{u_0^2}(0)t\big]}\in \mathrm{H}^1(\mathbb{T}).\]\end{proof}

In this lemma, note that both $a(t)$ and $c(t)$ are continuous.

Assume that $u_0$ has a jump discontinuity at $x_0\in\mathbb{T}$. Then, $\mathcal{G}(u_0)$ has a jump plus a cusp discontinuity at $x_0$ also. According to Lemma~\ref{lema1}, except for specific non-generic combinations of $p,\,q$ and $k$, $b(2\pi\frac{p}{q})$ has jump plus cusp discontinuities at the points $x_0+\frac{2\pi k}{q}$ for $k\in\{0,\ldots,q-1\}$.  This is a precise formulation of the claim \ref{I} made in the introduction. 

\smallskip

We now discuss the link between the revival result for \eqref{BO} and for \eqref{LBO}. Let \[A_k(p,q)=\frac{1}{q}\sum_{m=0}^{q-1} e^{2\pi i\frac{km+pm^2}{q}}.\]  According to \cite[Theorem~1]{BMP2025}, for all real-valued $u_0\in \mathrm{L}^2(\mathbb T)$, the solution to \eqref{LBO} at $t=2\pi\frac{p}{q}$ admits the representation  \[ v\Big(2\pi\frac{ p}{q},x\Big)= \operatorname{Re}\left[e^{-i\widehat{u_0^2}(0) 2\pi\frac{p}{q}}\sum_{k=0}^{q-1}A_k(p,q) (I+i\mathcal{H}) [u_0]\Big(x-2\pi\frac{k}{q}\Big)\right]. \] At the same time, by virtue of Lemma~\ref{lema1} using the definition \eqref{wodef} of $w_0$, we have \[u\Big(2\pi\frac{ p}{q},x\Big)= a\Big(2\pi\frac{p}{q}\Big)+\frac12 \operatorname{Re}\left[c\Big(2\pi \frac{p}{q}\Big)\sum_{k=0}^{q-1}A_k(p,q) (I+i\mathcal{H}) [\widetilde{u}_0]\Big(x-2\pi\frac{k}{q}\Big)\right]. \] 
Since $u_0$ and $\widetilde{u}_0$ have precisely the same discontinuities and the functions $a(t)$ and $c(t)$ are continuous, the two functions $v\big(2\pi \frac{p}{q}\big)$ and $u\big(2\pi \frac{p}{q}\big)$ have the same discontinuities,  up to possible cancellation due to the phase $c\big(2\pi \frac{p}{q}\big)$. The term  responsible for cusps, provided that $u_0$ has jumps, is the one associated to the action of Hilbert transform through the Szeg\"o operator.

\section{Regularity, irregularity and fractality} \label{3}
By virtue of the results of \cite{GKT2023}, it is known that, for all $s>-\frac12$, whenever $u_0\in \mathrm{H}^s(\mathbb{T})$, then $u(t)\in \mathrm{H}^s(\mathbb{T})$ for all $t>0$. In this section, assuming $u_0\in BV_0$, we consider the regularity of $u(t)$, for irrational $t$, in the H\"{o}lder scale and how it combines with the maximal Sobolev regularity for $u$ to yield a result on the fractal dimension of the graph of $u$.  

Our main result is the following. The first conclusion is \ref{II} from the introduction and the case $r=\frac12$ in the second conclusion is \ref{III}.

\begin{theorem} \label{theorem2} Let $u$ be the solution of \eqref{BO} corresponding to the initial condition $u_0:\mathbb{T}\longrightarrow \mathbb{R}$. Let $r\in \big[\frac12,1\big)$. Suppose that $u_0\in \mathrm{BV}_0(\mathbb{T}) \setminus \mathrm{H}^{r}(\mathbb T).$ Then, $u(t)\in\mathrm{C}^{\frac12_-}(\mathbb{T})$ for almost all $t\in\mathbb{R}\setminus 2\pi\mathbb{Q}$. However, $u(t)\not\in \mathrm{H}^{r}(\mathbb{T})$ for all $t\in\mathbb{R}\setminus 2\pi\mathbb{Q}$.  \end{theorem}

The proof of this theorem will be a consequence of two lemmas that we establish below and it is motivated by the following elementary observation. In the expression \eqref{Mouline2}, the term $w$ is the solution to \eqref{S}, therefore it has the same Sobolev regularity as $w_0$. If $w_0\in \mathrm{BV}\subset \mathrm{H}^{\frac12-}$, then $a(t)\in\mathrm{H}^{1-}$ and, due to the presence of the Volterra operator, for $u_0\in\mathrm{H}^s$ the term \[e^{i\partial_x^{-1}u(t)}\in\mathrm{H}^{(1+s)-},\] will gain one degree of Sobolev regularity. Therefore, the sharp regularity of $u(t)$ is fully encoded in the term $w(t)$. A precise statement to this effect is Lemma~\ref{lyonew} below. The condition that $u_0$ is real turns out to be essential for the validity of Theorem~\ref{theorem2}. 

Note that the assumption $u_0\in \mathrm{BV_0}$, does not imply $w_0\in \mathrm{BV}$. Indeed any jump discontinuity in $u_0$ generates an unbounded logarithmic cusp in $w_0=\mathcal{G}(u_0)$, thus $w_0$ cannot be of bounded variation. Hence, out first lemma is about the H\"{o}lder regularity of the solution to \eqref{S} for $w_0\in\mathcal{G}[\mathrm{BV}]\subseteq \Pi[\mathrm{BV}]$.

\begin{lemma} \label{prop1}  Let $w$ be the solution of \eqref{S} corresponding to the initial condition $w_0\in \Pi[\mathrm{BV}(\mathbb{T})]$. Then, $w(t)\in \mathrm{C}^{\frac12_-}(\mathbb{T})$ for almost all $t\in\mathbb{R}\setminus2\pi\mathbb{Q}$.  \end{lemma}

\begin{proof} The solution to \eqref{S} is \[w(t)=H_t* (\partial_x w_0),\]  where $H_t$ is the integrated fundamental solution of \eqref{S}. According to \cite[Lemma~2]{BMP2025}, we know that $\Pi(H_t)\in \mathrm{C}^{\frac12-}$ for almost all $t\in\mathbb{R}\setminus 2\pi\mathbb{Q}$. Let $w_0=\Pi g_0$ for $g_0\in \mathrm{BV}$. Then $\mu_0:=\partial_x g_0$ is a Radon measure. Since $\Pi$ and $\partial_x$ commute, we have that $\partial_x w_0=\Pi \mu_0$ and so, \[w(t)=H_t* \Pi \mu_0=\Pi (H_t) * \mu_0.\] Thus, the conclusion of the lemma follows from the fact that convolution with a bounded measure keeps the regularity of the $\mathrm{C}^\alpha$ scale.  \end{proof}

Before turning to our second lemma, we briefly comment about its context. As proved e.g. in \cite[Appendix A]{taobook},   any $v\in \mathrm{H}^1(\mathbb T)$ gives rise to bounded multiplication operators, $V(f):=vf$, $V:\mathrm{H}^r(\mathbb T)\longrightarrow \mathrm{H}^r(\mathbb T)$ for all $r\in[\frac12,1)$, where $\|V\|\leq C(r)\|v\|_{\mathrm{H}^1}$. The proof of this given in this reference involves an expansion in Littlewood-Paley projections and a frequency split, known as paraproduct or Bony decomposition. We employ a similar decomposition in the proof of the next lemma. 

\begin{lemma} \label{lyonew} Let $r>0$ be fixed. Let $f,w:\mathbb{T}\longrightarrow \mathbb{C}$ be two functions, such that \begin{enumerate}[label=\alph*)] \item \label{a)} $\frac{1}{f}\in \mathrm{L}^\infty(\mathbb{T})$, $f \in \mathrm{H}^{1+r}(\mathbb{T})$, \item\label{b)} $w\in\Pi [\mathrm{L}^2(\mathbb{T})]$ and $w\not\in \mathrm{H}^{r}(\mathbb{T})$.    \end{enumerate} Then, $\operatorname{Re}(fw)\not\in H^{r}(\mathbb{T})$. \end{lemma}

\begin{proof}   
We set \[T:=fw \qquad \text{and} \qquad S_n:=\sum_{m=0}^n P_m.\] Then, \[T=\left(\sum_{j=0}^\infty P_j f\right)\left(\sum_{k=0}^\infty P_k w\right)=\sum_{(j,k)\in \mathbb{N}_0^2}\big(P_jf\big)(P_k w)=T_1+T_2,\] where \[T_1:=\sum_{j=0}^\infty \big(P_j f\big)\big(S_{j+2}w\big) \quad \text{and} \quad T_2:=\sum_{k=3}\big(S_{k-2}f\big)(P_k w).\] 

We first show that $T_1\in \mathrm{H}^{r}$. According to the triangle inequality, \begin{equation} \label{triangle}\|T_1\|_{\mathrm{H}^r}\leq \sum_{j=0}^\infty \big\|(P_j f)(S_{j+2}w)\big\|_{\mathrm{H}^r}.\end{equation} From the restriction on the indices $k$, it follows that \[P_m\big[(P_jf)(P_k w)\big]=0,\]  for all $k\in\{0,\ldots,j+2\}$, whenever $|m-j|>2$. Then, \[ P_m\big[\big(P_jf\big)(S_{j+2} w)\big]= 0,\] for $|m-j|>2$.  Thus, by virtue of \eqref{iii)}, \begin{align*} \big\|(P_jf)(S_{j+2}w)\big\|^2_{\mathrm{H}^{r}} & \sim \sum_{m=0}^\infty 2^{2r m}\Big\|P_m\big[(P_jf)(S_{j+2}w)\big]\Big\|^2_{\mathrm{L}^{2}} \\  &=  \sum_{m=j-2}^{j+2} 2^{2r m}\Big\|P_m\big[(P_jf)(S_{j+2}w)\big]\Big\|^2_{\mathrm{L}^{2}} \\ & \lesssim  2^{2r j} \big\|(P_jf)(S_{j+2}w)\big\|^2_{\mathrm{L}^2} \\ &\lesssim  2^{2r j} \|P_jf\|^2_{\mathrm{L}^2}\|S_{j+2}w\|^2_{\mathrm{L}^\infty}.  \end{align*} We now estimate each of the norms in the product on the right hand side and substitute that in \eqref{triangle}, to get a bound for the $\mathrm{H}^r$ norm of $T_1$. 

On the one hand, from the second hypothesis in \ref{a)}, combined with \eqref{iii)}, it follows that\begin{equation*} \label{(star)} \sum_{n=0}^\infty 2^{(2+2r)n}\big\|P_nf\big\|^2_{\mathrm{L}^2}\sim \big\|f\big\|^2_{\mathrm{H}^{1+r}} <\infty. \end{equation*} Then, \begin{equation} \label{(star_t)} \big\|P_nf\big\|_{\mathrm{L}^2}\lesssim 2^{-(1+r )n},\end{equation} for all $n\in\mathbb{N}$.  On the other hand, the triangle inequality in $\mathrm{L}^\infty$, \eqref{ii)} and the Cauchy-Schwartz inequality, yield \begin{align*} \|S_{j+2}w\|_{\mathrm{L}^\infty}&\leq \sum_{k=0}^{j+2}\|P_k w\|_{\mathrm{L}^\infty} \leq \sum_{k=0}^{j+2}2^{\frac{k}{2}}\|P_k w\|_{\mathrm{L}^2} \\ &\leq \left(\sum_{k=0}^{j+2}2^k\right)^{\frac12} \left(\sum_{k=0}^{j+2} \|P_kw\|_{\mathrm{L}^2}^2\right)^{\frac12} \\ &\lesssim 2^{\frac{j}{2}}\|w\|_{\mathrm{L}^2}. \end{align*} Hence, \[  \|(P_jf)(S_{j+2}w)\big\|^2_{\mathrm{H}^{r}}\lesssim 2^{2r j}2^{-2(1+r)j} 2^{j}=2^{-j},  \] for all $j\in\mathbb{N}$. Thus, by virtue of \eqref{triangle}, $T_1\in \mathrm{H}^{r}$ as needed.

Now we show that $T_2\not\in \mathrm{H}^{r}$. Assume that $k> 2$.  From the first hypothesis in \ref{b)} and the restriction on the indices $j$, it follows that \[\big(P_jf\big)(P_k w)=P_k \Pi \big[\big(P_jf\big)(P_k w)\big],\] for all $j\in\{0,\ldots,k-2\}$. Therefore, \begin{equation} \label{(doublestar)} \big(S_{k-2}f\big)(P_k w)= P_k \Pi \big[\big(S_{k-2}f\big)(P_k w)\big].\end{equation} Hence, \begin{align*} \|T_2\|_{\mathrm{H}^{r}}^2&\sim \sum_{k=3}^\infty 2^{2r k}\Big\|P_k \Pi\big[\big(S_{k-2}f\big)(P_k w)\big]\Big\|^2_{\mathrm{L}^2}\\ &=\sum_{k=3}^\infty 2^{2r k}\big\|\big(S_{k-2}f\big)(P_k w)\big\|_{\mathrm{L}^2}^2.\end{align*} Now, from a standard re-writing of the triangle inequality and the first hypotheses in \ref{a)}, we get \begin{align*} \big\|\big(S_{k-2}f\big)(P_k w)\big\|_{\mathrm{L}^2} &\geq \big\|fP_k w\big\|_{\mathrm{L}^2}-\Big\|\Big(\big(I-S_{k-2}\big)f\Big)(P_k w)\Big\|_{\mathrm{L}^2} \\ & \gtrsim \|P_k w\|_{\mathrm{L}^2} - \left\|\left(\sum_{j=k-3}^{\infty} P_j f\right)(P_k w) \right\|_{\mathrm{L}^2} \\ & \geq \|P_k w\|_{\mathrm{L}^2} - \left\|\sum_{j=k-3}^{\infty} P_j f\right\|_{\mathrm{L}^\infty} \|P_k w\|_{\mathrm{L}^2} \end{align*} and so, \[\big\|\big(S_{k-2}f\big)(P_k w)\big\|_{\mathrm{L}^2}^2\gtrsim \frac13 \|P_kw\|^2_{\mathrm{L}^2}-\left\|\sum_{j=k-3}^{\infty} P_j f\right\|^2_{\mathrm{L}^\infty} \|P_k w\|^2_{\mathrm{L}^2}.\] Moreover, the triangle inequality in $\mathrm{L}^\infty$, \eqref{ii)} and \eqref{(star_t)}, yield \begin{align*}   \left\|\sum_{j=k-3}^{\infty} P_j f\right\|_{\mathrm{L}^\infty}& \leq \sum_{j=k-3}^{\infty}\big\|P_j f\big\|_{\mathrm{L}^\infty} \\ &\lesssim \sum_{j=k-3}^\infty2^{j\big(\frac12-1-r\big)}\lesssim 2^{-k(\frac12+r)}, \end{align*} then \[\left\|\sum_{j=k-3}^{\infty} P_j f\right\|^2_{\mathrm{L}^\infty} \|P_k w\|^2_{\mathrm{L}^2}\lesssim 2^{-k(1+2r)} \|P_kw\|_{\mathrm{L}^2}^2.\] Thus, the second hypothesis in \ref{b)} yields, \begin{align*} \|T_2\|^2_{\mathrm{H}^r}&\gtrsim \frac13 \sum_{k=3}^\infty 2^{2r k}\big\|P_k w\big\|_{\mathrm{L}^2}^2-\sum_{k=3}^\infty \|P_kw\|_{\mathrm{L}^2}^2 \\ &\geq \frac13 \sum_{k=3}^\infty 2^{2r k}\|P_k w\|_{\mathrm{L}^2}^2-\|w\|^2_{L^2}=\infty. \end{align*} So, $T_2\not\in \mathrm{H}^{r}$ as needed.

We complete the proof of the lemma as follows. From \eqref{(doublestar)} and the fact that the projections $P_k$ and $\Pi$ commute, it follows that $T_2\in\Pi [\mathrm{L}^2]$. Then, $\overline{T_2}\in [I-\Pi]\big(\mathrm{L}^2\big)$ and so $T_2+\overline{T_2}\not\in \mathrm{H}^{r}$. Since $T_1+\overline{T_1}\in \mathrm{H}^{r}$, we conclude that necessarily $T+\overline{T}\not\in \mathrm{H}^{r}$.
\end{proof}

\begin{proof}[Proof of Theorem~\ref{theorem2}]
Let $r\in[\frac12,1)$ be as in the hypothesis.  Recall the expression \[w_0=\mathcal{G}(u_0)=-i\Pi \big[u_0e^{-i\partial_x^{-1}u_0}\big].\] Since $u_0\not\in \mathrm{H}^r$, according to the mapping properties of $\mathcal{G}$ in the Sobolev spaces scale, we have that $w_0\not\in \mathrm{H}^{r}.$ Moreover, $w_0\in \Pi[\mathrm{BV}].$ Indeed, $u_0\in\mathrm{BV}\subset \mathrm{H}^{\frac12-}$, therefore \[e^{-i\partial_x^{-1}u_0}\in\mathrm{H}^{\frac32-}\subset\mathrm{BV}.\] Thus, since the space of functions of bounded variation form a Banach algebra 
\cite[p377--379]{Kolmogorov-Fomin}, 
we have that \[u_0e^{-i\partial_x^{-1}u_0}\in\mathrm{BV}.\] Hence, \[w_0\in \Pi[\mathrm{BV}]\setminus \mathrm{H}^r.\]    

Now, recall the expression \eqref{Mouline2} for the solution of \eqref{BO}, \[ u(t)=a(t)+2\operatorname{Re} \big[iw(t)e^{i\partial_x^{-1}u(t)}\big] .\] In it, $a(t)\in\mathrm{H}^{1-}$ for all $t\in\mathbb{R}$. By virtue of Lemma~\ref{prop1}, we have that $w(t)\in \mathrm{C}^{\frac12-},$ for almost all $t\in \mathbb{R}\setminus2\pi\mathbb{Q}$. Then, \[ w(t)e^{i\partial_x^{-1}u(t)}\in \mathrm{C}^{\frac12-},\] for almost all $t\in \mathbb{R}\setminus 2\pi\mathbb{Q}$. Since the same is then true for the real part of this expression, we  have $u(t)\in  \mathrm{C}^{\frac12-}$, for almost all $t\in \mathbb{R}\setminus 2\pi\mathbb{Q}$. This is the first conclusion of the theorem.

We now give a proof by contradiction of the second conclusion, though we remark that it could be derived directly by the time-reversibility of \eqref{BO} which implies that $u_0\in H^r$ if and only if $u\in H^r$. 

From the conditions on $w_0$, we know that $w(t)\not\in \mathrm{H}^r$ and $w(t)\in \Pi(\mathrm{L}^2),$ for any $t\in\mathbb{R}\setminus2\pi\mathbb{Q}$. Assume that $u(\tilde{t})\in\mathrm{H}^{r}$ for some $\tilde{t}\in \mathbb{R}\setminus 2\pi\mathbb{Q}$. Then, \[f=e^{i\partial_x^{-1}u(\tilde{t})}\in\mathrm{H}^{1+r}\] and $\frac{1}{f}=\overline{f}\in\mathrm{L}^\infty$. But we know that $w=w(\tilde{t})\not\in \mathrm{H}^{r}$.  Then, by virtue of Lemma~\ref{lyonew} with $r<1$, it follows then that $u(\tilde{t})\not\in \mathrm{H}^{r}$. This contradicts the original assumption. Therefore, \[u(t)\not\in \mathrm{H}^{r},\] for all $t\in \mathbb{R}\setminus 2\pi\mathbb{Q}$.  

\end{proof}

\begin{remark} \label{fractaldim}
Under the hypotheses of Theorem~\ref{theorem2}, for $r=\frac 12$, it follows that the graph of $u(t)$ has upper Minkowski dimension $D=\frac 32$ for almost all $t\in\mathbb{R}\setminus 2\pi\mathbb{Q}$. Indeed, $D\leq \frac32$ for almost all $t\in\mathbb{R}$, as a consequence of the fact that $u\in C^{\frac12-}$, see \cite[Corollary~11.2]{Falconer1990}. Moreover, $D\geq \frac32$ by virtue of \cite[Theorem~4.2]{Deliu-Jawerth92} and the fact that $u(t)\not\in \mathrm{H}^r(\mathbb{T})$ for $r>\frac 1 2$. \end{remark}

\medskip

\section*{Acknowledgements}
We are very grateful to Theo Koppenh\"{o}fer and Guopeng Li, for their useful comments during the preparation of this manuscript. 

\bibliographystyle{plain} \bibliography{bibliography}

@book{Kolmogorov-Fomin, author={Kolmogorov, A.N. and Fomin, S.V.}, title={Elementos de la Teor\'{\i}a de Funciones y del An\'{a}lisis Funcional},year={1972},publisher={Editorial Mir, Mosc\'{u}}}

@article{M2008, author={Molinet, L.}, title={Global well-posedness in {$L^2$} for the periodic {B}enjamin-{O}no equation}, journal={American Journal of Mathematics},volume={130},year={2008},pages={2793--2798}}

@article{Tao2004, author={Tao, T.},title={Global well-posedness of the {B}enjamin-{O}no equation},journal={Journal of Hyperbolic Differential Equations},year={2004},volume={1},pages={27--49}}

@article{bronsard,
  title={On the convergence of explicit formulas for $L^2$ solutions to the Benjamin-Ono and continuum Calogero-Moser equations},
  author={Bronsard, Yvonne Alama and Laurens, Thierry},
  journal={arXiv preprint arXiv:2602.19046},
  year={2026}
}

@article{PeterDavePaper, title={New revival phenomena for linear integro-differential equations}, author={Boulton, L. and Olver, P. and Pelloni, B. and Smith, D.}, journal={Studies in Applied Mathematics},year={2021},volume={147}, pages={1209--1239}}

@article{DaveSmithpaper, title={Revivals and fractalization}, author={D.A. Smith}, journal={Dyn. Syst. Web}, year={2020}, volume={2}, pages={1-8}}

@article{M2012,
  title={The {C}auchy problem for the {B}enjamin--{O}no equation in {$L^2$} revisited},
  author={Molinet, Luc and Pilod, Didier},
  journal={Analysis \& PDE},
  volume={5},
  number={2},
  pages={365--395},
  year={2012},
  publisher={Mathematical Sciences Publishers}
}

@book{taobook,
  title={Nonlinear dispersive equations: local and global analysis},
  author={Tao, T.},
  number={106},
  year={2006},
  publisher={American Mathematical Soc.}
}

@article{molinet,
  title={Global well-posedness in L 2 for the periodic Benjamin-Ono equation},
  author={Molinet, Luc},
  journal={American journal of mathematics},
  volume={130},
  number={3},
  pages={635--683},
  year={2008},
  publisher={Johns Hopkins University Press}
}

@article{erdougan2013global, title={Global smoothing for the periodic {KdV} evolution}, author={Erdo{\u{g}}an, M.B. and Tzirakis, N.}, journal={International Mathematics Research Notices}, volume={2013}, number={20}, pages={4589--4614}, year={2013}, publisher={OUP} }

@article{erdogan2013talbotpaper, title = {Talbot effect for the cubic non-linear {S}chr{\"o}dinger equation on the torus}, author = "Erdo{\u{g}}an, M.B. and Tzirakis, N.", year = "2013", volume = "20", pages = "1081--1090", journal = "Mathematical Research Letters", publisher = "International Press of Boston, Inc.", number = "6" }

@book{erdougan2016dispersive, title={Dispersive {PDEs}}, author={Erdo{\u{g}}an, M.B. and Tzirakis, N.}, year={2016}, publisher={Cambridge University Press} }

@article{chen2014numerical, title={Numerical simulation of nonlinear dispersive quantization}, author={Chen, G. and Olver, P.J.}, journal={Discrete \& Continuous Dynamical Systems A}, volume={34}, number={3}, pages={991}, year={2014}, publisher={American Institute of Mathematical Sciences} }

@article{CKSKK2024,title={Quantum revivals and fractality for the {S}chr{\"o}dinger equation},author={Cho, G. and Kim, J. and Seo, I. and Kim, S. and Kwon, Y.}, journal={Reports on Mathematical Physics},volume={93},year={2024},pages={129--143}}

@article{lamatematica,
  title={The jagged landscape of periodic dispersion and the phenomenon of revivals},
  author={Pelloni, Beatrice},
  journal={La Matematica},
  volume={5},
  number={2},
  pages={31},
  year={2026},
  publisher={Springer}
}

@article{BMP2025,
title={Jumps, cusps and fractals in the solution of the periodic linear {B}enjamin-{O}no
equation},
journal={Proceedings of the Royal Society of Edinburgh},
author={Boulton, L. and MacPherson, B. and Pelloni, B.},
volume={},
year={2025},
pages={}}

@article{BFP2024,
title={The phenomenon of revivals on complex potential {S}chr{\"o}dinger's equation},
journal={Zeitschrift f{\"u}r Analysis und ihre Anwendungen},
author={Boulton, L. and Farmakis, G. and Pelloni, B.},
volume={43},
year={2024},
pages={401-416}}

@article{Deliu-Jawerth92,
  title={Geometrical dimension versus smoothness},
  journal={Constructive Approximation},
  author={A.~Deliu and B.~Jawerth},
  volume={8},
  year={1992},
pages={211--222}}

@book{Falconer1990,
author = {Falconer, K.},
title = {Fractal Geometry: Mathematical Foundations and Applications},
year={1990},
publisher = {John Wiley \& Sons, New York}
}

@article{chousionis2015, title={Fractal solutions of linear and nonlinear dispersive partial differential equations}, author={Chousionis, V. and Erdo{\u{g}}an, M.B. and Tzirakis, N.}, journal={Proceedings of the London Mathematical Society}, volume={110}, number={3}, pages={543--564}, year={2015}, publisher={Oxford University Press} }

@incollection{rodnianskikapitanski1999,
	title={Does a quantum particle know the time?},
	author={Kapitanski, L. and Rodnianski, I.},
	booktitle={Emerging Applications of Number Theory},
	pages={355--371},
	year={1999},
	publisher={Springer}
}

@article{GKT2023,title={On smoothing properties and {T}ao's gauge transform of the {B}enjamin-{O}no equation on the torus}, author={G{\'e}rard, P. and Kappeler, T. and Topalov, P.}, year={2024}, journal={Annales Scientifiques de l'\'{E}cole Normale Sup\'{e}rieure}, volume={4},number={57},pages={1233--1270}}

\vfill

\end{document}